\documentclass[11pt]{article}

\usepackage[a4paper,margin=27mm]{geometry}
\usepackage[T1]{fontenc}
\usepackage{lmodern}
\usepackage{microtype}
\usepackage{amsmath,amssymb,amsthm,mathtools,mathrsfs,bm}
\usepackage{xcolor}
\usepackage{enumitem}
\usepackage{cite}
\usepackage[colorlinks=true,linkcolor=red,citecolor=blue,urlcolor=blue]{hyperref}

\newtheorem{theorem}{Theorem}[section]
\newtheorem{maintheorem}[theorem]{Main Theorem}
\newtheorem{lemma}[theorem]{Lemma}
\newtheorem{proposition}[theorem]{Proposition}
\newtheorem{corollary}[theorem]{Corollary}

\newtheorem{remark}[theorem]{Remark}

\newcommand{\Cay}{\operatorname{Cay}}

\newcommand{\F}{\mathbb F}
\newcommand{\C}{\mathbb C}
\newcommand{\Spec}{\operatorname{Spec}}
\newcommand{\diag}{\operatorname{diag}}

\newcommand{\one}{\mathbf 1}
\newcommand{\SL}{\operatorname{SL}}
\newcommand{\GL}{\operatorname{GL}}
\newcommand{\PGL}{\operatorname{PGL}}
\newcommand{\K}{\mathcal K}
\newcommand{\Ttree}{\mathscr T}
\newcommand{\cB}{\mathscr B}
\newcommand{\cD}{\mathscr D}
\newcommand{\cL}{\mathscr L}
\newcommand{\cP}{\mathscr P}

\title{A proof of Ustimenko's eigenvalue conjecture for the graphs $D(k,q)$ via Bruhat--Tits quotients}
\author{Fuyuan Yang$^{1,3}$, Hongyan Cai$^{2}$, Chao Zhang$^{3}$, Qiang Sun$^{4,*}$}
\date{}

\begin{document}
\maketitle

\footnotetext[1]{School of General Education, Moutai Institute, 564507, Renhuai, China.}
\footnotetext[2]{Department of Mathematics, School of Mathematics and Statistics, Guizhou University, 550025, Guiyang, China.}
\footnotetext[3]{State Key Laboratory of Public Big Data, School of Mathematics and Statistics, Guizhou University, Guiyang, 550025, China.}
\footnotetext[4]{School of Mathematical Science, Yangzhou University, 225002, Yangzhou, China.}
\renewcommand{\thefootnote}{}
\footnotetext[5]{E-mail addresses: fyyang9@163.com (F. Yang), sally-chy@163.com (H. Cai), zhangc@amss.ac.cn (C. Zhang).}
\renewcommand{\thefootnote}{*}
\footnotetext[6]{Corresponding author. E-mail: qsun1987@163.com.}
\renewcommand{\thefootnote}{\arabic{footnote}}

\begin{abstract}
The graphs $D(k,q)$ introduced by Lazebnik and Ustimenko over the finite field $\F_q$ are $q$-regular and bipartite. Ustimenko's eigenvalue conjecture dates back to 2003 and asserts that the second largest adjacency eigenvalue of every connected component of $D(k,q)$ is at most $2\sqrt q$ for all $k\ge2$. In this paper, we completely resolve this conjecture.
We first consider the case $k=4n-5$ with $n\ge2$. By encoding the line coordinates as $2\times2$ matrices over the truncated polynomial ring $\F_q[T]/(T^n)$, we show that two lines with a common neighboring point have the same determinant. Moreover, each determinant fiber admits a coset incidence representation on the kernel of reduction modulo $T$ in $\SL_2(\F_q[T]/(T^n))$. By adjoining one projective direction, we identify the resulting incidence graph with the subgraph induced by the first two levels of a principal congruence quotient of a Bruhat--Tits tree. Papikian's results on Ramanujan diagrams, which rely on Drinfeld's theorem, together with an operator norm comparison, give the desired bound for $k=4n-5$. Finally, the natural covering tower extends the bound to all $k\ge2$.
\end{abstract}



\section{Introduction}\label{sec:introduction}

Let $q$ be a prime power, $\F_q$ the finite field of order $q$, and $k\ge2$ an integer. The graph $D(k,q)$ is bipartite, with point set and line set given by two disjoint copies of $\F_q^k$.  We write $p=(p_1,\ldots,p_k)$ and $\ell=[\ell_1,\ldots,\ell_k]$. A point $p$ and a line $\ell$ are adjacent precisely when
\begin{equation}\label{eq:D-first}
 p_2+\ell_2=p_1\ell_1,
 \qquad
 p_3+\ell_3=p_1\ell_2,
\end{equation}
where the second equation is imposed only if $k\ge3$, and, for $4\le i\le k$,
\begin{equation}\label{eq:D-tail}
 p_i+\ell_i=
 \begin{cases}
 p_1\ell_{i-2},& i\equiv2,3\pmod4,\\
 p_{i-2}\ell_1,& i\equiv0,1\pmod4.
 \end{cases}
\end{equation}
We use the equivalent coordinate representation of $D(k,q)$ described in~\cite[Section~6.1, Proposition~38 and the subsequent paragraph]{LW26}. These graphs were introduced by Lazebnik and Ustimenko~\cite{LU95} in connection with extremal problems for graphs of large girth. Their connected components provide strong lower bounds for the maximum number of edges of graphs of prescribed order and girth~\cite{LUW95}. The connectivity and structure of $D(k,q)$ have been studied in~\cite{LUW96,LV04,LW01}; for a recent survey of graphs defined by triangular systems of polynomial equations, we refer to Lazebnik and Wang~\cite{LW26}. Moreover, the defining equations show that $D(k,q)$ is $q$-regular: for each vertex, every choice of the first coordinate of a neighbor determines a unique neighbor.

The exact number of girth cycles in $D(4,q)$ was determined in~\cite{YCZS26}. For related algebraically defined graphs, the Cayley structure and semisymmetry of Lie graphs were studied in~\cite{YSZ22}, and the edge-girth-regularity of Wenger and linearized Wenger graphs was investigated in~\cite{YSZ23}.

A connected $q$-regular bipartite graph is Ramanujan if every adjacency eigenvalue other than $\pm q$ has absolute value at most $2\sqrt{q-1}$. Explicit constructions of Ramanujan graphs were given by Lubotzky, Phillips and Sarnak~\cite{LPS88} and, in degree $q+1$ for arbitrary prime powers $q$, by Morgenstern~\cite{Mor94}. The relation between eigenvalues and expansion is discussed in detail in~\cite{HLW06}. Although $D(k,q)$ need not be Ramanujan~\cite{MSW17}, the bound $2\sqrt q$ proposed by Ustimenko~\cite{U03} for the second largest eigenvalue of each connected component is formulated as a conjecture in~\cite[Conjecture~1.1]{MSW17} and~\cite[Conjecture~72]{LW26}. For fixed $q>4$, this would give a positive uniform spectral gap as $k$ increases.

Since $D(k,q)$ need not be connected, we call the eigenvalues $\pm q$ on each connected component \emph{principal} and all other adjacency eigenvalues \emph{nontrivial}. By the symmetry of the spectrum of a bipartite graph, the conjecture is equivalent to bounding the absolute values of all nontrivial eigenvalues by $2\sqrt q$. For a graph $G$, we denote the set of distinct adjacency eigenvalues by $\Spec G$.

The spectra of $D(2,q)$ and $D(3,q)$ were determined by Li, Lu and Wang~\cite{LLW09}; these graphs are isomorphic to the first two Wenger graphs. The spectra of the general Wenger graphs were subsequently determined in~\cite{CLL14}. Moorhouse, Sun and Williford~\cite{MSW17} proved Ustimenko's conjecture for $k=4$ by determining the entire spectrum of $D(4,q)$. Gupta and Taranchuk~\cite{GT24} established the bound for $k=5,6$ in odd characteristic. In our earlier manuscript~\cite{YSZ26}, we proved the case $k=5$ for even $q$ using nonabelian Cayley graphs and Artin--Schreier--Witt character sums. In this paper, we prove the conjecture for all $k\ge2$ and all prime powers $q$.

Our main result is the following.

\begin{maintheorem}\label{thm:main}
For every prime power $q$, every integer $k\ge2$, and every adjacency eigenvalue $\lambda$ of $D(k,q)$ with $\lambda\ne\pm q$, we have
\[
 |\lambda|\le2\sqrt q.
\]
Equivalently, every connected component of $D(k,q)$ has second largest adjacency eigenvalue at most $2\sqrt q$.
\end{maintheorem}

Our proof uses the period-four structure of the defining equations to represent the line coordinates by matrices over a truncated polynomial ring. This leads to a coset incidence graph, which can be completed by adding one projective direction. The completed graph is then identified with the subgraph induced by the first two levels of a principal-congruence quotient of a Bruhat--Tits tree. Papikian's results~\cite[Theorems~3.9 and~4.2]{Pap16} give an eigenvalue bound for this completed graph, from which the conjectured bound follows by restriction. The proof applies without any restriction on the characteristic of $\F_q$.

The paper is organized as follows. In Section~\ref{sec:cover} we reduce the proof to the case $k\equiv3\pmod4$ by graph coverings. Section~\ref{sec:matrix} develops the matrix model. In Section~\ref{sec:fibers} we give the coset incidence representation and its projective completion, and in Section~\ref{sec:BT} we identify the completed graph with a subgraph of a Bruhat--Tits quotient. Section~\ref{sec:ramanujan} establishes the spectral bound for the completed graph. Section~\ref{sec:deletion} proves Main Theorem~\ref{thm:main}, and Section~\ref{sec:consequences} contains concluding remarks.

\section{The covering tower}\label{sec:cover}

For $k\ge3$, define $\pi_k:D(k,q)\longrightarrow D(k-1,q)$ by deleting the last coordinate on both partite sets.

\begin{lemma}\label{lem:cover}
The map $\pi_k$ is a $q$-sheeted graph covering.  In particular, $\Spec D(k-1,q)\subseteq\Spec D(k,q)$, and the lifting map on each eigenspace is injective.
\end{lemma}

\begin{proof}
Fix $p=(p_1,\ldots,p_k)$.  Once $\ell_1\in\F_q$ is chosen, equations \eqref{eq:D-first}--\eqref{eq:D-tail} determine successively and uniquely $\ell_2,\ell_3,\ldots,\ell_k$. Hence the $q$ neighbors of $p$ are naturally indexed by $\ell_1\in\F_q$.  If the last coordinate is deleted, the same recursion, stopped at index $k-1$, shows that these $q$ neighbors map bijectively onto the neighborhood of $\pi_k(p)$ in $D(k-1,q)$.

The line side is analogous.  Once a line $\ell$ is fixed and $p_1\in\F_q$ is prescribed, the equations determine $p_2,\ldots,p_k$ successively and uniquely.  Therefore the neighborhood map is also a bijection at every line vertex.  Thus $\pi_k$ is a graph covering.  Each fiber has cardinality $q$, because after the first $k-1$ coordinates are fixed the deleted final coordinate is arbitrary.

Let $A_{k-1}$ and $A_k$ denote the adjacency operators.  If $f$ is a function on $D(k-1,q)$, then the local bijection of neighborhoods gives, for every vertex $v$ of $D(k,q)$,
\[
 (A_k(f\circ\pi_k))(v)
 =\sum_{u\sim v}f(\pi_k(u))
 =\sum_{w\sim\pi_k(v)}f(w)
 =(A_{k-1}f)(\pi_k(v)).
\]
Hence $A_{k-1}f=\lambda f$ implies $A_k(f\circ\pi_k)=\lambda(f\circ\pi_k)$.  The lifting map is injective because $\pi_k$ is surjective.
\end{proof}

The same spectral embedding is noted in~\cite[Section~7]{GT24}; see also~\cite[Section~3C]{LW01}.

\begin{corollary}\label{cor:reduce}
It is enough to prove Main Theorem~\ref{thm:main} for $k=4n-5\equiv3\pmod4$ with $n\ge2$.
\end{corollary}

\begin{proof}
Given $k\ge2$, let $K\ge k$ be the least integer with $K\equiv3\pmod4$.  Repeated application of Lemma~\ref{lem:cover} lifts every eigenvalue of $D(k,q)$ to an eigenvalue of $D(K,q)$. Since this preserves the eigenvalue itself, the bound for the nontrivial spectrum of $D(K,q)$ implies the same bound for $D(k,q)$.
\end{proof}

\section{The period-four matrix model}\label{sec:matrix}

Fix $n\ge2$ and put $k=4n-5$ and $R_n=\F_q[T]/(T^n)$, where $(T^n)$ is the principal ideal generated by $T^n$. We identify each element of $R_n$ with its unique polynomial representative of degree less than $n$. Let $M_2(R_n)$ be the ring of $2\times2$ matrices over $R_n$ and let $I$ denote the $2\times2$ identity matrix.
For a line $\ell=[\ell_1,\ldots,\ell_{4n-5}]$, define
\begin{equation}\label{eq:L}
 L(\ell)=I+TX_1(\ell)+\sum_{j=2}^{n-1}T^jX_j(\ell)\in M_2(R_n),
\end{equation}
where
\begin{equation}\label{eq:X1}
 X_1(\ell)=
 \begin{pmatrix}
 \ell_2&-\ell_1\\
 \ell_3&-\ell_2
 \end{pmatrix}
\end{equation}
and, for $2\le j\le n-1$,
\begin{equation}\label{eq:Xj}
 X_j(\ell)=
 \begin{pmatrix}
 \ell_{4j-3}&-\ell_{4j-4}\\
 \ell_{4j-1}&-\ell_{4j-2}
 \end{pmatrix}.
\end{equation}
For $n=2$ the sum in \eqref{eq:L} is empty.

For $a\in\F_q$, set
\begin{equation}\label{eq:Na}
 N_a=
 \begin{pmatrix}
 a&-1\\
 a^2&-a
 \end{pmatrix}
 =\binom{1}{a}(a,-1).
\end{equation}
By \eqref{eq:Na},
\begin{equation}\label{eq:Nnil}
 N_a^2=0,
 \qquad
 \operatorname{tr}(N_a)=0,
 \qquad
 \det N_a=0.
\end{equation}

The following lemma characterizes when two lines have a common neighbor in terms of their associated matrices.

\nopagebreak[4]
\begin{lemma}\label{lem:transfer}
Let $\ell$ and $m$ be lines of $D(4n-5,q)$, fix $a\in\F_q$, and put $t=m_1-\ell_1$. Then $\ell$ and $m$ have a common neighboring point $p$ with $p_1=a$ if and only if
\begin{equation}\label{eq:transfer}
 L(m)=(I+tTN_a)L(\ell).
\end{equation}
If $\ell\ne m$, then $t\ne0$.
\end{lemma}

\begin{proof}
Assume first that $p$ is adjacent to both $\ell$ and $m$, and write $d_i=m_i-\ell_i$. Subtracting the first two defining equations gives
\begin{equation}\label{eq:d123}
 d_1=t,
 \qquad
 d_2=at,
 \qquad
 d_3=a^2t.
\end{equation}
Consequently,
\[
 X_1(m)-X_1(\ell)
 =t\begin{pmatrix}a&-1\\a^2&-a\end{pmatrix}
 =tN_a,
\]
which is exactly the coefficient of $T$ in \eqref{eq:transfer}.

For $n\ge3$, the coefficient of $T^2$ must be treated separately because the equations for indices $2$ and $3$ are the initial equations \eqref{eq:D-first}.  From the common point $p$ we have $p_2=a\ell_1-\ell_2$ and $p_3=a\ell_2-\ell_3$. Subtracting the instances of \eqref{eq:D-tail} for $i=4,5,6,7$ gives
\[
 \begin{array}{ll}
 d_4=p_2t=t(a\ell_1-\ell_2),
 &d_5=p_3t=t(a\ell_2-\ell_3),\\[1mm]
 d_6=ad_4=at(a\ell_1-\ell_2),
 &d_7=ad_5=at(a\ell_2-\ell_3),
 \end{array}
\]
Equivalently,
\begin{equation}\label{eq:T2check}
 X_2(m)-X_2(\ell)=tN_aX_1(\ell).
\end{equation}
Indeed,
\[
 N_aX_1(\ell)=
 \begin{pmatrix}
 a\ell_2-\ell_3&-a\ell_1+\ell_2\\
 a^2\ell_2-a\ell_3&-a^2\ell_1+a\ell_2
 \end{pmatrix},
\]
so multiplication by $t$ gives the entries $d_5,-d_4,d_7,-d_6$ of $X_2(m)-X_2(\ell)$.

For $3\le j\le n-1$, we use the uniform recurrence for the remaining coefficients.  Since $4j-6\equiv2\pmod4$ and $4j-5\equiv3\pmod4$, \eqref{eq:D-tail} gives
\[
 p_{4j-6}=a\ell_{4j-8}-\ell_{4j-6},
 \qquad
 p_{4j-5}=a\ell_{4j-7}-\ell_{4j-5}.
\]
Subtracting the corresponding instances of \eqref{eq:D-tail} for the two lines yields
\begin{align*}
 d_{4j-4}&=t(a\ell_{4j-8}-\ell_{4j-6}),\\
 d_{4j-3}&=t(a\ell_{4j-7}-\ell_{4j-5}),\\
 d_{4j-2}&=at(a\ell_{4j-8}-\ell_{4j-6}),\\
 d_{4j-1}&=at(a\ell_{4j-7}-\ell_{4j-5}).
\end{align*}
Direct multiplication gives
\begin{equation}\label{eq:generalcoeff}
 X_j(m)-X_j(\ell)=tN_aX_{j-1}(\ell),
 \qquad 3\le j\le n-1.
\end{equation}
Writing $X_j=X_j(\ell)$, we combine \eqref{eq:d123}, \eqref{eq:T2check}, and \eqref{eq:generalcoeff} with
\[
 (I+tTN_a)L(\ell)
 =I+T(X_1+tN_a)
 +\sum_{j=2}^{n-1}T^j\bigl(X_j+tN_aX_{j-1}\bigr)
\]
to obtain \eqref{eq:transfer}. For $n=2$ only the coefficient of $T$ occurs; for $n=3$ the argument stops after the $T^2$ calculation.

Conversely, suppose \eqref{eq:transfer} holds.  Let $p$ be the unique neighbor of $\ell$ satisfying $p_1=a$, and let $m'$ be the unique neighbor of $p$ satisfying $m'_1=\ell_1+t$.  The forward direction already proved gives $L(m')=(I+tTN_a)L(\ell)=L(m)$. The map $\ell\mapsto L(\ell)$ is injective by inspection of the coefficients in \eqref{eq:X1}--\eqref{eq:Xj}; hence $m'=m$, and $m$ shares the neighbor $p$ with $\ell$.  Finally, if $t=0$, then \eqref{eq:transfer} gives $L(m)=L(\ell)$, hence $m=\ell$.
\end{proof}

\section{Determinant fibers and projective completion}\label{sec:fibers}

By \eqref{eq:Nnil}, $\det(I+tTN_a)=1$. Therefore Lemma~\ref{lem:transfer} has the following immediate consequence.

\begin{lemma}\label{lem:det}
If two lines $\ell$ and $m$ have a common neighboring point, then $\det L(\ell)=\det L(m)$. Moreover, $\det L(\ell)\in1+T^2R_n$.
\end{lemma}

\begin{proof}
The first assertion follows by taking determinants in \eqref{eq:transfer}.  Since $L(\ell)\equiv I+TX_1(\ell)\pmod{T^2}$, the coefficient of $T$ in $\det L(\ell)$ is $\operatorname{tr}X_1(\ell)=0$ by \eqref{eq:X1}.  The constant term is $1$.
\end{proof}

For $\delta\in1+T^2R_n$, define $\cL_\delta=\{\ell:\det L(\ell)=\delta\}$. Let $\cP_\delta$ be the set of points incident with a line in $\cL_\delta$, and let $\cD_\delta$ be the induced bipartite subgraph on $\cL_\delta\sqcup\cP_\delta$.  Lemma~\ref{lem:det} implies that every line through a point in $\cP_\delta$ belongs to the same determinant fiber.  Thus $\cD_\delta$ is a union of connected components of $D(4n-5,q)$, not necessarily a single component.

Define
\begin{equation}\label{eq:Kn}
 \K_n=
 \ker\left(\SL_2(R_n)\longrightarrow\SL_2(\F_q)\right)
 =\{g\in\SL_2(R_n):g\equiv I\pmod T\}.
\end{equation}

\begin{proposition}\label{prop:torsor}
Suppose $\cL_\delta\ne\varnothing$.  The map $\ell\mapsto L(\ell)$ is a bijection from $\cL_\delta$ onto
\[
 X_\delta=
 \{L\in M_2(R_n):L\equiv I\pmod T,\ \det L=\delta\}.
\]
The group $\K_n$ acts simply transitively on $X_\delta$ by left multiplication (that is, for each pair $L,L'\in X_\delta$, there is a unique $g\in\K_n$ with $L'=gL$).
\end{proposition}

\begin{proof}
Injectivity follows from \eqref{eq:X1}--\eqref{eq:Xj}: the coefficient of $T$ recovers $\ell_1,\ell_2,\ell_3$, and for each $j\ge2$ the four entries of the coefficient of $T^j$ recover $\ell_{4j-4},\ell_{4j-3},\ell_{4j-2},\ell_{4j-1}$.

Conversely, let $L=I+TY_1+\cdots+T^{n-1}Y_{n-1}\in X_\delta$. Because $\delta\in1+T^2R_n$, the coefficient of $T$ in $\det L$ is $\operatorname{tr}Y_1=0$. Hence $Y_1$ has a unique expression
\[
 Y_1=\begin{pmatrix}\ell_2&-\ell_1\\\ell_3&-\ell_2\end{pmatrix}.
\]
For each $j\ge2$, an arbitrary matrix $Y_j$ has a unique expression in the form \eqref{eq:Xj}.  These coefficients define a unique line $\ell$, and by construction $L=L(\ell)$ and $\det L(\ell)=\delta$.

Finally, if $L,L'\in X_\delta$, then $g=L'L^{-1}$ satisfies $g\equiv I\pmod T$ and $\det g=1$.  Hence $g\in\K_n$ and $L'=gL$.  Such $g$ is unique, proving simple transitivity.
\end{proof}

Now fix $\delta$ with $\cL_\delta\ne\varnothing$ and choose $L_*\in X_\delta$.  Proposition~\ref{prop:torsor} labels every line of $\cL_\delta$ uniquely by $g\in\K_n$ through $L(\ell)=gL_*$. For $a\in\F_q$ define $H_a=\{I+tTN_a:t\in\F_q\}$. By $N_a^2=0$, this is a subgroup of $\K_n$ isomorphic to the additive group of $\F_q$.

We can now describe the points and incidences of $\cD_\delta$ using cosets of these subgroups. For a subgroup $H$ of a group $G$, write $H\backslash G=\{Hg:g\in G\}$ for the set of right cosets.

\begin{proposition}\label{prop:coset}
Under the above line labeling, $\cD_\delta$ is isomorphic to the bipartite incidence graph
\begin{equation}\label{eq:coset}
 \cL_\delta=\K_n,
 \qquad
 \cP_\delta=\coprod_{a\in\F_q}H_a\backslash\K_n,
 \qquad
 g\sim H_ag.
\end{equation}
\end{proposition}

\begin{proof}
Fix a line labeled by $g\in\K_n$ and $a\in\F_q$.  There is a unique neighboring point $p(a,g)$ with first coordinate $p_1=a$, because after $p_1$ is prescribed the equations determine all remaining point coordinates uniquely.  Lemma~\ref{lem:transfer} shows that a line labeled by $g'$ is incident with this same point if and only if $g'=h g$ for some $h\in H_a$. Thus the entire line-star of $p(a,g)$ is exactly the coset $H_ag$, and $p(a,g)$ depends only on that coset.

If two cosets $H_ag$ and $H_ag'$ determine the same point, then their sets of incident line labels are the same, hence the cosets are equal.  Cosets belonging to different values of $a$ cannot represent the same point because $a$ is the first point coordinate.  Conversely, every point of $\cP_\delta$ is incident with some labeled line $g$ and has some first coordinate $a$, and therefore is represented by $H_ag$.  This proves both the vertex bijection and the incidence rule.
\end{proof}

The image and kernel of $N_a$ are both the one-dimensional subspace spanned by $(1,a)^\top$. To include the remaining projective direction, define
\begin{equation}\label{eq:Ninfty}
 N_\infty=
 \begin{pmatrix}0&0\\1&0\end{pmatrix},
 \qquad
 H_\infty=\{I+tTN_\infty:t\in\F_q\}.
\end{equation}
As $N_\infty^2=0$, the group $H_\infty$ also has order $q$. The subgroups $H_a$ for $a\in\mathbb P^1(\F_q)=\F_q\cup\{\infty\}$ are pairwise distinct.  Indeed, if $N_a=cN_b$ for finite $a,b$, comparison of the $(1,2)$ entry gives $c=1$ and then the $(1,1)$ entry gives $a=b$; $N_\infty$ is distinguished by its zero $(1,2)$ entry.

Define the completed graph
\begin{equation}\label{eq:B}
 \cB_n:\qquad
 V_0=\K_n,
 \qquad
 V_1=\coprod_{a\in\mathbb P^1(\F_q)}H_a\backslash\K_n,
 \qquad
 g\sim H_ag.
\end{equation}
Every vertex in $V_0$ has degree $q+1$, while every vertex in $V_1$ has degree $q$. Moreover, under the labeling in Proposition~\ref{prop:coset}, $\cD_\delta$ is obtained from $\cB_n$ by deleting all vertices in the family $H_\infty\backslash\K_n$ and the incident edges.

\section{Identification with the Bruhat--Tits quotient}\label{sec:BT}

Put $A=\F_q[T]$, $F_\infty=\F_q((T^{-1}))$, and $\Gamma=\GL_2(A)$, where $F_\infty$ is the field of formal Laurent series in $T^{-1}$ over $\F_q$. Let $\Ttree$ be the $(q+1)$-regular Bruhat--Tits tree of $\PGL_2(F_\infty)$ (see~\cite[Chapter~II]{Ser80}).  For $n\ge2$, let $\Gamma_n= \Gamma((T^n)) =\{\gamma\in\GL_2(A):\gamma\equiv I\pmod{T^n}\}$. Since $A^\times=\F_q^\times$, every element of $\Gamma_n$ has determinant $1$.

\subsection{The finite quotient group}

Let $\overline\Gamma_n=\Gamma/\Gamma_n$ and $\widehat G_n=\{M\in\GL_2(R_n):\det M\in\F_q^\times\}$.

\begin{lemma}\label{lem:finitequotient}
Reduction modulo $T^n$ induces an isomorphism $\overline\Gamma_n\cong\widehat G_n$. Moreover, $\widehat G_n=\K_n\rtimes\GL_2(\F_q)$, where constant matrices give the indicated copy of $\GL_2(\F_q)$.
\end{lemma}

\begin{proof}
The determinant of every matrix in $\Gamma$ is a unit of $A$, hence an element of $\F_q^\times$.  Thus the reduction image is contained in $\widehat G_n$.  Conversely, let $M\in\widehat G_n$ and write $c=\det M\in\F_q^\times$.  Then $D_cM\in\SL_2(R_n)$, where $D_c=\diag(c^{-1},1)$. Carbone--Cobbs--Murray prove that
\[
 \SL_2(\F_q[T])\longrightarrow\SL_2(\F_q[T]/(g))
\]
is surjective for every nonzero polynomial $g$ \cite[Proposition~2.2, p.~434]{CCM11}.  Applying this with $g=T^n$, choose $S\in\SL_2(A)$ reducing to $D_cM$.  Then $\diag(c,1)S\in\Gamma$ reduces to $M$.  The kernel of reduction is exactly $\Gamma_n$, proving the first assertion.

For the semidirect product, take $M\in\widehat G_n$ and let $c_0=M\bmod T\in\GL_2(\F_q)$.  Since $\det M\in\F_q^\times$, its reduction equals $\det c_0$, and therefore $h=Mc_0^{-1}$ has determinant $1$ and is congruent to $I$ modulo $T$. Hence $h\in\K_n$ and $M=hc_0$.  The decomposition is unique because $\K_n\cap\GL_2(\F_q)=\{I\}$.
\end{proof}

\subsection{The first two levels and their stabilizers}

In the proof of his Theorem~4.2, Papikian uses the standard ray in $\Gamma\backslash\Ttree$ and the stabilizers \cite[Theorem~4.2 and its proof, pp.~241--242]{Pap16}
\begin{equation}\label{eq:Gi}
 \mathcal G_0=\GL_2(\F_q),
 \qquad
 \mathcal G_i=
 \left\{
 \begin{pmatrix}c&b\\0&d\end{pmatrix}\in\Gamma:
 \deg b\le i
 \right\}\quad(i\ge1).
\end{equation}
Here $c,d\in\F_q^\times$. Type-$i$ vertices of $\Gamma_n\backslash\Ttree$ are the double cosets $\mathcal G_i\backslash\Gamma/\Gamma_n$, and type-$i$ edges, which join vertices of types $i$ and $i+1$, are $(\mathcal G_i\cap\mathcal G_{i+1})\backslash\Gamma/\Gamma_n$; see \cite[Theorem~4.2, proof, pp.~241--242]{Pap16}.  The same levelled-coset description for principal congruence quotients is developed in Carbone--Cobbs--Murray \cite[Sections~2.3--2.5, pp.~433--434]{CCM11}.

Let $C_0$ and $C_1$ be the images of the groups $\mathcal G_0$ and $\mathcal G_1$ in \eqref{eq:Gi} under reduction modulo $T^n$.  Because $\Gamma_n$ is normal, the double-coset spaces above are the coset spaces of these images.  We need one elementary intersection fact.

\begin{lemma}\label{lem:imageintersection}
For $n\ge2$, the image of $\mathcal G_0\cap\mathcal G_1$ in $\overline\Gamma_n$ equals $B_0=C_0\cap C_1$, where $B_0$ is the subgroup of constant upper-triangular matrices in $\GL_2(\F_q)$.
\end{lemma}

\begin{proof}
The image of $\mathcal G_0\cap\mathcal G_1$ is clearly contained in $C_0\cap C_1$ and is exactly the image of the constant upper-triangular subgroup.  Conversely, take $x\in C_0\cap C_1$. There exist $g_0\in\mathcal G_0$ and $g_1\in\mathcal G_1$ with $g_0\Gamma_n=g_1\Gamma_n$.  Thus $g_1-g_0$ has all entries divisible by $T^n$.  Every entry of $g_1-g_0$ has degree at most $1$, while $n\ge2$; hence $g_1=g_0$.  Therefore $g_0$ is constant upper triangular and $x\in B_0$.
\end{proof}

Let
\begin{equation}\label{eq:U}
 U=\K_n\cap C_1
 =\left\{I+tT\begin{pmatrix}0&1\\0&0\end{pmatrix}:t\in\F_q\right\}.
\end{equation}
The group $C_0=\GL_2(\F_q)$ acts transitively on $\mathbb P^1(\F_q)$, and the constant upper-triangular subgroup $B_0$ is the stabilizer of a projective point.  Hence $B_0\backslash C_0$ has $q+1$ elements and is naturally identified with $\mathbb P^1(\F_q)$.  We choose representatives
\begin{equation}\label{eq:ca}
 c_a=\begin{pmatrix}1&0\\-a&1\end{pmatrix}
 \quad(a\in\F_q),
 \qquad
 c_\infty=\begin{pmatrix}0&-1\\1&0\end{pmatrix}.
\end{equation}
These matrices represent distinct cosets in $B_0\backslash C_0$, since left multiplication by $B_0$ preserves the projective direction of the bottom row. Direct multiplication using \eqref{eq:U} and \eqref{eq:ca} gives
\begin{equation}\label{eq:conj}
 c_a^{-1}Uc_a=H_a,
 \qquad a\in\mathbb P^1(\F_q),
\end{equation}
where the conjugated nilpotent matrix is $-N_a$ for every $a\in\mathbb P^1(\F_q)$ and $t$ ranges over $\F_q$.

This conjugacy relation allows us to identify the first two levels of the quotient with the completed graph.

\begin{proposition}\label{prop:BT}
The graph $\cB_n$ is naturally isomorphic to the subgraph of $\Gamma_n\backslash\Ttree$ induced by the vertices of types $0$ and $1$.
\end{proposition}

\begin{proof}
By Lemma~\ref{lem:finitequotient}, $\overline\Gamma_n=\K_n\rtimes C_0$. Hence every coset in $C_0\backslash\overline\Gamma_n$ contains exactly one element of $\K_n$, so the type-$0$ vertices are identified with $\K_n$.

For type $1$, write an arbitrary element of $\overline\Gamma_n$ as $cg$ with $c\in C_0$ and $g\in\K_n$.  Modulo left multiplication by $B_0=C_0\cap C_1$, the element $c$ has a unique representative $c_a$ with $a\in\mathbb P^1(\F_q)$.  Thus every type-$1$ vertex has the form $C_1c_ag$. Reduction modulo $T$ sends $C_1$ onto $B_0$ and $g$ to $I$, so equality of two such cosets implies equality of their representatives in $B_0\backslash C_0$. Hence their indices $a$ agree. For fixed $a$,
\begin{align*}
 C_1c_ag=C_1c_ag'
 &\Longleftrightarrow
 g'g^{-1}\in c_a^{-1}C_1c_a\cap\K_n\\
 &\Longleftrightarrow
 g'g^{-1}\in c_a^{-1}(C_1\cap\K_n)c_a\\
 &\Longleftrightarrow
 g'g^{-1}\in H_a,
\end{align*}
where normality of $\K_n$ in $\overline\Gamma_n$ is used in the second equivalence and \eqref{eq:conj} in the third.  Hence the type-$1$ vertices are exactly $\coprod_{a\in\mathbb P^1(\F_q)}H_a\backslash\K_n$.

By Lemma~\ref{lem:imageintersection}, the type-$0$ edges are the cosets $B_0\backslash\overline\Gamma_n$.  The edge represented by $B_0c_ag$ maps to the two endpoint cosets $C_0c_ag=C_0g$ and $C_1c_ag$. Under the identifications just established, these are the vertices $g$ and $H_ag$.  Therefore the endpoint maps coincide exactly with the incidence rule in \eqref{eq:B}.  This proves the isomorphism.
\end{proof}

For a vertex $v$ and an edge $e$ of $\Ttree$, let $(\Gamma_n)_v$ and $(\Gamma_n)_e$ denote their stabilizers in $\Gamma_n$, respectively. Let $Z(\F_q)=\{aI:a\in\F_q^\times\}$ be the scalar subgroup. Following Papikian~\cite[Equation~(4), p.~228]{Pap16}, the weights of the images $\tilde v$ and $\tilde e$ in $\Gamma_n\backslash\Ttree$ are
\[
 w(\tilde v)=[(\Gamma_n)_v:Z(\F_q)\cap\Gamma_n],\qquad
 w(\tilde e)=[(\Gamma_n)_e:Z(\F_q)\cap\Gamma_n],
\]
where $[\cdot:\cdot]$ denotes the index of a subgroup. Here $Z(\F_q)\cap\Gamma_n=\{I\}$. The next lemma shows that all these weights are trivial on the subgraph of interest.

\begin{lemma}\label{lem:weights}
All vertex and edge weights inherited from Papikian's weighted quotient on the type-$0$--$1$ subgraph are equal to $1$.
\end{lemma}

\begin{proof}
The stabilizer in $\Gamma_n$ of the standard type-$0$ vertex is $\Gamma_n\cap\mathcal G_0$.  Since an element of $\mathcal G_0$ is constant, congruence to $I$ modulo $T^n$ forces it to be $I$.  Similarly, an element
\[
 \begin{pmatrix}c&b_0+b_1T\\0&d\end{pmatrix}\in\mathcal G_1
\]
that belongs to $\Gamma_n$ must satisfy $c=d=1$ and $b_0=b_1=0$, because $n\ge2$.  Hence the standard type-$1$ stabilizer is also trivial.  The same argument applies to $\mathcal G_0\cap\mathcal G_1$, so the standard type-$0$ edge stabilizer is trivial.

Since $\Gamma_n$ is normal in $\Gamma$, all stabilizers of translates are also trivial. Papikian's weights are stabilizer indices, so the weights in the first two levels and on their connecting edges are $1$. This agrees with the description of principal congruence quotients in~\cite[p.~434, Remark~2.3(2) and the preceding paragraph]{CCM11}.
\end{proof}

\begin{remark}\label{rem:char2}
The preceding argument uses the actual principal-congruence quotient $\Gamma_n\backslash\Ttree$.  It does not use the different PGL coset construction whose connectedness problem in characteristic two is analyzed by Carbone--Cobbs--Murray; see \cite[Introduction, pp.~431--432; Sections~3--4]{CCM11}.  Thus no parity restriction on $q$ enters the proof.
\end{remark}

\section{The Ramanujan estimate on the completed graph}\label{sec:ramanujan}

Let $\mathscr X_n=\Gamma_n\backslash\Ttree$. In the weighted quotient, each edge $e$ from $u$ to $v$ contributes $w(v)/w(e)$ to the adjacency operator at $v$. Orthogonality is with respect to the vertex measure $1/w(v)$. An alternating function is constant on each partite set, with opposite values. We use the following results of Papikian~\cite[Section~3]{Pap16}.

\begin{lemma}[{\cite[Theorems~3.9 and~4.2]{Pap16}}]\label{thm:Pap}
The weighted quotient $\mathscr X_n$ is a $(q+1)$-regular Ramanujan diagram.  If $M$ denotes the upper edge of the spectrum of its adjacency operator on the orthogonal complement of the constant and alternating functions, then $M\le2\sqrt q$. Moreover, let $Y$ be a finite connected subgraph of $\mathscr X_n$ on $N\ge2$ vertices, with inherited weights and with the property that every ambient edge whose two endpoints lie in $Y$ is also an edge of $Y$.  If $\lambda_1\le\lambda_2\le\cdots\le\lambda_N$ are the eigenvalues of the inherited adjacency operator of $Y$, then
\[
 -M\le\lambda_2,
 \qquad
 \lambda_{N-1}\le M.
\]
\end{lemma}

\begin{proof}
Papikian's Theorem~4.2 states that $\Gamma'\backslash\Ttree$ is a $(q+1)$-regular Ramanujan diagram for every congruence subgroup $\Gamma'$ of $\GL_2(\F_q[T])$ \cite[Theorem~4.2, p.~241]{Pap16}; applying it to $\Gamma'=\Gamma_n$ gives the first assertion.  Condition~(ix) in the definition of a Ramanujan diagram gives $M\le2\sqrt q$~\cite[Section~3.13, p.~240]{Pap16}. The finite-subgraph inequalities follow from Theorem~3.9 and the symmetry of the spectrum of the diagram~\cite[Lemma~3.8 and Theorem~3.9]{Pap16}; the induced-edge hypothesis is stated immediately before Theorem~3.9.  Papikian explains in the proof of Theorem~4.2 that the deep input for condition~(ix) is the function-field Ramanujan--Petersson theorem proved by Drinfeld; see \cite[Theorem~4.2, proof, pp.~242--243]{Pap16} and \cite{Dri88}.
\end{proof}

Let $B$ be a connected component of $\cB_n$, and put $V_i(B)=V(B)\cap V_i$ for $i=0,1$. By Proposition~\ref{prop:BT}, $B$ is a finite connected induced subgraph of $\mathscr X_n$: the first two levels induce $\cB_n$, and no edge of $\cB_n$ joins distinct components. Moreover, by Lemma~\ref{lem:weights}, all inherited weights on $B$ are $1$, so its inherited adjacency operator is the ordinary adjacency operator.

The coset model also proves directly that $B$ is $(q+1,q)$-biregular.  Each $g\in V_0(B)$ has one neighbor $H_ag$ for each $a\in\mathbb P^1(\F_q)$, and each point-coset $H_ag$ contains exactly $q$ line labels.

For a finite set $S$, write $\C^S$ for the space of complex vectors indexed by $S$ with the standard Hermitian inner product, and $\one_S$ for the all-one vector. Let $M_B:\C^{V_0(B)}\longrightarrow\C^{V_1(B)}$ be the biadjacency matrix, with rows indexed by $V_1(B)$ and columns by $V_0(B)$. For a complex matrix $X$, write $X^*$ for its conjugate transpose, and use $\|\cdot\|_2$ for the Euclidean norm.

\begin{proposition}\label{prop:completed}
Every singular value of $M_B$ other than the largest one is at most $2\sqrt q$.  Equivalently,
\begin{equation}\label{eq:completednorm}
 \|M_Bf\|_2\le2\sqrt q\,\|f\|_2
 \qquad
 \text{for every }f\perp\one_{V_0(B)}.
\end{equation}
\end{proposition}

\begin{proof}
For brevity, in this proof write $V_i=V_i(B)$ for $i=0,1$. Biregularity gives
\[
 M_B\one_{V_0}=q\one_{V_1},
 \qquad
 M_B^*\one_{V_1}=(q+1)\one_{V_0}.
\]
Therefore $M_B^*M_B\one_{V_0}=q(q+1)\one_{V_0}$. Let $\sigma_1(M_B)\ge\sigma_2(M_B)\ge\cdots$ be the singular values of $M_B$. Since $B$ is connected, the nonnegative matrix $M_B^*M_B$ is irreducible (equivalently, one may apply Perron--Frobenius to the connected bipartite adjacency matrix).  Hence its top eigenvalue is simple, and $\sigma_1(M_B)=\sqrt{q(q+1)}$ with right singular vector $\one_{V_0}$.

The adjacency matrix of $B$ is
\[
 A_B=
 \begin{pmatrix}
 0&M_B^*\\
 M_B&0
 \end{pmatrix}.
\]
Its nonzero eigenvalues are $\pm\sigma_j(M_B)$, with the same multiplicities.  Because $B$ is connected, Perron--Frobenius applied to $A_B$ shows that the extremal pair $\pm\sigma_1(M_B)$ is simple.  Put $N=|V(B)|$ and order the eigenvalues of $A_B$ as $\lambda_1(A_B)\le\cdots\le\lambda_N(A_B)$. Lemma~\ref{thm:Pap} gives
\[
 \lambda_2(A_B)\ge -M,
 \qquad
 \lambda_{N-1}(A_B)\le M.
\]
Since $B$ is bipartite, its adjacency spectrum is symmetric about zero.  Hence every adjacency eigenvalue other than the two extremal eigenvalues belongs to $[-M,M]$.  Consequently $\sigma_j(M_B)\le M\le2\sqrt q$ for $j\ge2$. The right singular space for $\sigma_1(M_B)$ is spanned by $\one_{V_0}$.  Expanding any $f\perp\one_{V_0}$ in an orthonormal basis of right singular vectors therefore yields \eqref{eq:completednorm}.
\end{proof}

\section{Proof of Main Theorem~\ref{thm:main}}\label{sec:deletion}

We first show that deleting the added projective direction preserves the required bound.

Fix a determinant fiber $\cD_\delta$ and a connected component $C$ of it, with line set $L(C)$ and point set $P(C)$. Let $N_C:\C^{L(C)}\longrightarrow\C^{P(C)}$ be its biadjacency matrix.  The graph $C$ is connected and $q$-regular on both sides, so $N_C$ has largest singular value $q$, and this singular value is simple.

\begin{proposition}\label{prop:deletion}
Every singular value $\sigma$ of $N_C$ other than $q$ satisfies $\sigma\le2\sqrt q$.
\end{proposition}

\begin{proof}
Let $f\ne0$ be a right singular vector with $N_C^*N_Cf=\sigma^2f$ and $\sigma<q$. Because $C$ is connected and $q$-regular, the eigenspace of $N_C^*N_C$ for $q^2$ is spanned by $\one_{L(C)}$.  Hence
\begin{equation}\label{eq:orth}
 f\perp\one_{L(C)}.
\end{equation}

Let $B$ be the connected component of $\cB_n$ containing $C$, and extend $f$ by zero to all line vertices $V_0(B)$; call the extension $\widetilde f$.  Equation \eqref{eq:orth} gives $\widetilde f\perp\one_{V_0(B)}$. Therefore Proposition~\ref{prop:completed} gives
\begin{equation}\label{eq:MBf}
 \|M_B\widetilde f\|_2\le2\sqrt q\,\|\widetilde f\|_2
 =2\sqrt q\,\|f\|_2.
\end{equation}

The graph $\cD_\delta$ is obtained from $\cB_n$ by deleting the $a=\infty$ point vertices.  If a finite-direction point vertex $x$ of $B$ is adjacent to a line vertex of $C$, then the same edge is present in $\cD_\delta$, so $x$ belongs to the connected component $C$.  Conversely, all point vertices of $C$ are retained because they correspond to finite directions.  Consequently the restriction of $M_B\widetilde f$ to the finite-direction rows is equal to $N_Cf$ on the rows $P(C)$ and is zero on all other finite-direction rows.  The additional nonzero coordinates, if any, occur only among the deleted $a=\infty$ rows.

Hence $N_Cf$ is obtained from $M_B\widetilde f$ by restricting to the coordinates in $P(C)$, and $\|N_Cf\|_2\le\|M_B\widetilde f\|_2$. Combining this with \eqref{eq:MBf} gives
\[
 \sigma\|f\|_2
 =\|N_Cf\|_2
 \le2\sqrt q\,\|f\|_2,
\]
so $\sigma\le2\sqrt q$.
\end{proof}

\begin{corollary}\label{cor:mod4}
For every $n\ge2$ and every prime power $q$, all adjacency eigenvalues $\lambda\ne\pm q$ of $D(4n-5,q)$ satisfy $|\lambda|\le2\sqrt q$.
\end{corollary}

\begin{proof}
By Lemma~\ref{lem:det}, every connected component of $D(4n-5,q)$ lies inside a determinant subgraph $\cD_\delta$.  Fix such a connected component $C$.  Its adjacency matrix has block form
\[
 \begin{pmatrix}
 0&N_C^*\\
 N_C&0
 \end{pmatrix}.
\]
Its nonzero eigenvalues are the signed singular values of $N_C$.  The singular value $q$ yields the principal pair $\pm q$; Proposition~\ref{prop:deletion} bounds every other singular value by $2\sqrt q$. Any zero adjacency eigenvalues satisfy the bound as well.
\end{proof}

\begin{proof}[Proof of Main Theorem~\ref{thm:main}]
By Corollary~\ref{cor:reduce}, it suffices to establish the bound for $D(4n-5,q)$ with $n\ge2$, which is precisely Corollary~\ref{cor:mod4}.
\end{proof}

\section{Concluding remarks}\label{sec:consequences}

The proof explains the significance of the period four in the definition of $D(k,q)$.  Four new coordinates become the four entries of one new coefficient of a $2\times2$ matrix over a thicker truncated polynomial ring.  Thus increasing $k$ by four changes $R_n$ to $R_{n+1}$ without changing the form of the elementary collinearity multipliers $I+tTN_a$.

Moreover, the line-halved graph on every determinant fiber for $k\equiv3\pmod4$, in which distinct lines are adjacent if they have a common neighboring point, admits a uniform Cayley description. Indeed, by Lemma~\ref{lem:transfer} and Proposition~\ref{prop:torsor}, two line labels $g,g'\in\K_n$ are distinct and have a common neighboring point if and only if $g'g^{-1}\in \bigcup_{a\in\F_q}(H_a\setminus\{I\})$. Hence the line-halved graph on $\cL_\delta$ is the Cayley graph
\[
 \Cay\left(\K_n,
 \bigcup_{a\in\F_q}(H_a\setminus\{I\})\right).
\]
Here we use the convention that $g$ and $g'$ are adjacent in $\Cay(G,S)$ if and only if $g'g^{-1}\in S$. The connection set need not generate $\K_n$; accordingly this Cayley graph may be disconnected.

Determining the complete adjacency spectrum of $D(k,q)$, including multiplicities, remains an interesting problem. It would also be interesting to investigate whether analogous spectral bounds hold for graphs defined by the same incidence equations over other finite commutative rings.

\section*{Declaration of competing interest}
The authors declare that they have no competing interests.

\section*{Data availability}
No datasets were generated or analyzed in this theoretical study.

\section*{Declaration of generative AI and AI-assisted technologies in the manuscript preparation process}

The first draft of this manuscript was completed on 14 August 2026. During the development and preparation of this work, the authors used OpenAI's ChatGPT (GPT-5.6) to check algebraic derivations and logical consistency, search for relevant literature, and improve the exposition. The matrix model underlying the proof was developed by the authors building on their previous work. In developing the proof, the AI tool was mainly used to identify relevant results on Bruhat--Tits quotients. The authors determined the research direction, reviewed and edited the manuscript, and take full responsibility for the scientific content and accuracy of the article.

\section*{Acknowledgements}

This work is supported by the Natural Science Research Project of Colleges and Universities of Guizhou Education Department (No. Qianjiaoji[2024]267), Guizhou Provincial Basic Research Program (Grant Nos. QN[2025]020, ZD[2025]085, MS[2026]141, KJLYRC[2026]091), National Natural Science Foundation of China (Grant No. 12461006), and Yangzhou Innovation Capability Enhancement Fund (Grant No. YZ2024245).

\end{document}